\documentclass[11pt]{amsart}

\usepackage{amsmath,amssymb,amsthm,mathtools}
\usepackage[T1]{fontenc}
\usepackage{lmodern}
\usepackage{enumitem}
\usepackage[margin=1.15in]{geometry}
\usepackage[hidelinks]{hyperref}

\newtheorem{theorem}{Theorem}[section]
\newtheorem{lemma}[theorem]{Lemma}
\newtheorem{proposition}[theorem]{Proposition}
\newtheorem{corollary}[theorem]{Corollary}
\theoremstyle{definition}
\newtheorem{definition}[theorem]{Definition}
\newtheorem{question}[theorem]{Question}
\theoremstyle{remark}
\newtheorem{remark}[theorem]{Remark}

\numberwithin{equation}{section}
\newcommand{\R}{\mathbb{R}}
\newcommand{\C}{\mathbb{C}}
\newcommand{\K}{\mathbb{K}}
\newcommand{\N}{\mathbb{N}}

\newcommand{\ip}[2]{\langle #1, #2 \rangle}
\newcommand{\sgn}{\text{sgn}}
\newcommand{\ipR}[2]{\langle #1, #2 \rangle_{\R}}
\newcommand{\norm}[1]{\lVert #1 \rVert}
\newcommand{\nPhi}[1]{\lVert #1 \rVert_{\Phi}}
\newcommand{\abs}[1]{\lvert #1 \rvert}
\renewcommand{\Re}{\operatorname{Re}}
\newcommand{\sd}{\Delta_h^2}
\newcommand{\BJ}{\perp_{\mathrm{BJ}}}
\newcommand{\Step}[1]{\par\smallskip\noindent\emph{#1}\ }
\newcommand{\Sph}{S_{\ell_2(\K)}}

\title[A renorming of $\ell_2$ without monotone basic sequences]
{An equivalent norm on $\ell_2$ without monotone basic sequences}

\author{Nischal Bhattarai}
\address{Texas A\&M University, College Station, TX 77843, USA}
\email{nbhattarai@tamu.edu}

\subjclass[2020]{Primary 46B03, 46B15; Secondary 46B20}
\keywords{Monotone basic sequence, renorming, Birkhoff--James orthogonality,
Luxemburg norm, norm-one projection}

\begin{document}

\begin{abstract}
Whether every infinite-dimensional Banach space contains a monotone basic sequence
is a well-known open problem, recorded in the monographs of Singer, of H\'ajek,
Montesinos Santaluc\'ia, Vanderwerff and Zizler, and of Fabian, Habala, H\'ajek,
Montesinos and Zizler. We answer it in the negative. For $\K = \R$ and $\K = \C$ we
construct an explicit equivalent norm on the Hilbert space $\ell_2(\K)$ in which no
three nonzero vectors form a monotone basic sequence; in particular the renormed space
contains no infinite monotone basic sequence. The norm is the Luxemburg norm of a
convex perturbation of $\frac12\norm{x}_2^2$ by weighted high-frequency oscillations
along a dense sequence of directions, and it is of class $C^2$ away from the origin.
The argument shows more generally that no two-dimensional subspace is
Birkhoff--James orthogonal to a nonzero vector. Consequently the renormed space has no
one-complemented subspace of dimension at least two other than itself, giving an
explicit infinite-dimensional space without nontrivial norm-one projections, in the
spirit of the finite-dimensional theorems of Bohnenblust and of Bosznay and Garay.
\end{abstract}

\maketitle

\tableofcontents

\section{Introduction}\label{sec:intro}

A sequence $(x_n)$ of nonzero vectors in a normed space $(X,\norm{\cdot})$ is a
\emph{monotone basic sequence} if every partial-sum projection on its linear span has
norm one, that is,
\begin{equation}\label{eq:monotone}
  \Bigl\|\sum_{i=1}^{k} a_i x_i\Bigr\| \le \Bigl\|\sum_{i=1}^{m} a_i x_i\Bigr\|
\end{equation}
for all $1 \le k \le m$ and all scalars $a_1,\dots,a_m$. By Mazur's classical
construction, every infinite-dimensional Banach space contains, for every
$\varepsilon > 0$, a basic sequence with basis constant at most $1 + \varepsilon$
(see, e.g., \cite{FHHMZ2011,LT1977}), and by a theorem of Day \cite{Day1962} every
Banach space contains an asymptotically monotone basic sequence. Whether one can take
$\varepsilon = 0$, that is, whether every infinite-dimensional Banach space contains a
monotone basic sequence, is a well-known open problem. It is recorded in the
monographs of Singer \cite[Problem~1.1, p.~60]{Singer1981}, H\'ajek, Montesinos
Santaluc\'ia, Vanderwerff and Zizler \cite[p.~6]{HSVZ2008}, and Fabian, Habala,
H\'ajek, Montesinos and Zizler \cite[p.~220]{FHHMZ2011}; see also \cite{Barroso2019}.
In the words of \cite[\S4.9]{FHHMZ2011}:
\begin{quote}
\emph{It is apparently an open problem whether every Banach space contains a
monotone subbasis,}
\end{quote}
a subbasis being a basic sequence in the terminology of \cite{FHHMZ2011}.

The problem is already visible in dimension three. An elementary observation
(Lemma~\ref{lem:three-dim}) shows that a normed space contains a monotone basic
sequence of length three if and only if some three-dimensional subspace $F$ contains
a two-dimensional subspace that is one-complemented in $F$. In particular, a
three-dimensional normed space has a monotone basis exactly when it has a nontrivial
one-complemented subspace. Such spaces are rare. Bohnenblust \cite{Bohn1941} proved
that a sufficiently generic subspace of $\ell_p^n$ admits no nontrivial projection of
norm one, and Bosznay and Garay \cite{BG1986} proved that for every $n \ge 3$ the
$n$-dimensional real normed spaces without nontrivial one-complemented subspaces form
an open dense subset of the Banach--Mazur compactum. Thus a generic three-dimensional
real normed space has no monotone basis.

These results do not decide the infinite-dimensional question. A space without
monotone basic sequences must avoid one-complemented planes in \emph{every}
three-dimensional subspace simultaneously. For a fixed three-dimensional space this is
an open condition on the norm, but the margin by which a norm avoids one-complemented
planes degenerates as the norm approaches a Euclidean one, and by Dvoretzky's theorem
\cite{Dvoretzky1961} every infinite-dimensional Banach space contains
three-dimensional subspaces arbitrarily close to Euclidean. Since one-complementation
is an exact, isometric condition, approximate information about the norm cannot rule
it out, and finite-dimensional genericity arguments cannot simply be assembled into an
infinite-dimensional example. The construction below instead produces an obstruction
that is exact and uniform over all three-dimensional subspaces.

\subsection*{Main result}

We show that the answer to this question is negative, already for an isomorph of
Hilbert space.

\begin{theorem}[Informal version of Theorem~\ref{thm:main}]
For $\K \in \{\R, \C\}$ there is an equivalent norm $\nPhi{\cdot}$ on $\ell_2(\K)$
satisfying $2^{-1/2}\norm{x}_2 \le \nPhi{x} \le (3/2)^{1/2}\norm{x}_2$ such that no
three nonzero vectors of $(\ell_2(\K),\nPhi{\cdot})$ form a monotone basic sequence.
\end{theorem}

The length three is optimal: in every normed space of dimension at least two, every
nonzero vector is the first term of a monotone basic sequence of length two
(Remark~\ref{rem:length-two}). The proof yields a stronger structural statement
(Theorem~\ref{thm:noBJ}): no two-dimensional subspace of
$(\ell_2(\K),\nPhi{\cdot})$ is Birkhoff--James orthogonal to a nonzero vector.
Consequently, the renormed space has no one-complemented subspace of dimension at
least two other than the whole space (Corollary~\ref{cor:projections}).
Randrianantoanina \cite[Section~7]{Randrianantoanina2001} observed that
infinite-dimensional Banach spaces without nontrivial one-complemented subspaces
should exist, suggesting a modification of a hereditarily indecomposable space as a
candidate, and asked whether every Banach space admits such an equivalent norm
\cite[Question~7.3]{Randrianantoanina2001}. Corollary~\ref{cor:projections} provides
an explicit example, isomorphic to Hilbert space. A small
modification gives, for every $\varepsilon > 0$, such a norm with
$\norm{x}_2 \le \norm{x} \le (1 + \varepsilon)\norm{x}_2$ (Remark~\ref{rem:almost}).

\subsection*{Idea of the construction}

The norm $\nPhi{\cdot}$ is the Luxemburg norm whose unit sphere is $\{\Phi = 1\}$, where
\[
  \Phi(x) = \frac12\norm{x}_2^2
    + \sum_{j=1}^\infty 2^{-j}\,\phi_{M_j}\bigl(\abs{\ip{x}{a_j}}\bigr),
  \qquad
  \phi_M(t) = \frac{t^2}{2} + \frac{1-\cos(Mt)}{M^2},
\]
$(a_j)$ is dense in $\Sph$, and $M_{j+1} = M_j^2$. Thus we add to the Hilbert norm a
tiny convex ripple of frequency $M_j$ in each direction $a_j$. The ripples keep the
second derivative of $\Phi$ bounded, but their third derivatives are unbounded, and
this is what the proof detects.

If a two-dimensional subspace $E$ were Birkhoff--James orthogonal to a unit vector
$v$, the derivative of $\Phi$ in the direction $v$ would vanish along the unit sphere
of $E$. We choose $k$ and coordinates $p, q$ in $E$ so that $\ip{q}{a_k} = 0$; then
along the unit sphere of $E$ the $k$-th ripple contributes an exact sine wave of
frequency of order $M_k$. A second difference at the scale $1/M_k$ sees this wave at
size about $2^{-k}M_k^{-1}$, while all other terms contribute at most
$O(M_{k-1}M_k^{-2})$. Since $M_k = M_{k-1}^2$, the derivative cannot vanish, a
contradiction.

\subsection*{Organization}

Section~\ref{sec:prelim} fixes notation and defines the norm. Section~\ref{sec:main}
states the main results and derives their corollaries from
Theorem~\ref{thm:noBJ}. Sections~\ref{sec:gamma} and~\ref{sec:Phi} develop the
calculus of the oscillatory profile and of $\Phi$. Section~\ref{sec:reduction}
reduces Birkhoff--James orthogonality to a vanishing derivative and normalizes the
configuration. Section~\ref{sec:curve} describes the level curve as a graph with
uniform bounds. Section~\ref{sec:separation} carries out the frequency separation and
proves Theorem~\ref{thm:noBJ}. Section~\ref{sec:remarks} contains concluding remarks
and questions.

\section{Preliminaries and the construction}\label{sec:prelim}

\subsection{Scalars, inner products, derivatives}

Throughout, $\K \in \{\R, \C\}$. For $\zeta \in \K$ we write $\overline{\zeta}$ for
the complex conjugate (the identity if $\K = \R$). As is standard in Banach space
theory, the space $\ell_2(\K)$ carries the inner product
\[
  \ip{x}{y} := \sum_{n=1}^\infty x_n\, \overline{y_n} ,
\]
which is linear in the first variable and conjugate-linear in the second, and the
norm $\norm{x}_2 = \ip{x}{x}^{1/2}$. For a normed space $X$ we write
$S_X := \{x \in X : \norm{x} = 1\}$ for its unit sphere; in particular
\[
\Sph = \{x \in \ell_2(\K) : \norm{x}_2 = 1\}
\]
always denotes the unit sphere of the Hilbert norm. We also use the real inner product
$\ipR{x}{y} := \Re \ip{x}{y}$, for which $(\ell_2(\K), \ipR{\cdot}{\cdot})$ is a real
Hilbert space with the same norm. All derivatives in this paper are real Fr\'echet
derivatives. If $F\colon \ell_2(\K) \to \R$ is differentiable at $x$, its gradient
$\nabla F(x)$ is the unique vector with $DF(x)d = \ipR{\nabla F(x)}{d}$ for all $d$.
On the scalar field $\K$, regarded as a real inner product space, the inner product is
$(\zeta, \delta) \mapsto \Re(\zeta\overline{\delta})$ and the norm is $\abs{\cdot}$.

For a function $f$ defined on an interval $J \subseteq \R$ with values in a normed
space, and for $t \in \R$, $h \ge 0$ with $t \pm h \in J$, we write
\[
  \sd f(t) := f(t + h) + f(t - h) - 2 f(t)
\]
for the second difference. We use the \emph{mean value inequality} in the following
form: 
\begin{lemma}[Mean Value Inequality]\label{lem:mean_value_inequality}
Let $Y$ be a normed space, $g\colon [a, b] \to Y$ continuous and differentiable on
$(a,b)$, and $B\colon [a,b] \to \R$ continuous, differentiable on $(a,b)$, with
$\norm{g'(t)} \le B'(t)$ on $(a, b)$. Then $\norm{g(b) - g(a)} \le B(b) - B(a)$. In
particular, if $\norm{g'} \le K$ then $\norm{g(b) - g(a)} \le K(b - a)$, and a map with
$\norm{DF} \le K$ on a convex set is $K$-Lipschitz there. 
\end{lemma}
\begin{proof}
See, e.g., \cite[\S8.5]{Dieudonne1969}.
\end{proof}

\subsection{Monotone basic sequences and Birkhoff--James orthogonality}

\begin{definition}\label{def:BJ}
Let $(X, \norm{\cdot})$ be a normed space over $\K$. A vector $x \in X$ is
\emph{Birkhoff--James orthogonal} to $y \in X$, written $x \BJ y$, if
$\norm{x} \le \norm{x + \mu y}$ for all $\mu \in \K$ \cite{Birkhoff1935,James1947}.
A subset $E \subseteq X$ is Birkhoff--James orthogonal to $y$, written $E \BJ y$, if
$e \BJ y$ for every $e \in E$.
\end{definition}

\begin{definition}\label{def:monotone}
Let $n \in \N \cup \{\infty\}$ with $n \ge 1$. A finite or infinite sequence
$(x_i)_{i=1}^{n}$ of nonzero vectors in $X$ is a \emph{monotone basic sequence of
length $n$} if inequality~\eqref{eq:monotone} holds for all integers
$1 \le k \le m \le n$ (with $m < \infty$) and all scalars $a_1, \dots, a_m \in \K$.
\end{definition}

For infinite sequences this is the usual notion of a basic sequence with basis
constant one, that is, a monotone subbasis in the terminology of \cite{FHHMZ2011}.
The first three terms of a monotone basic sequence of length at least three form a
monotone basic sequence of length three.

\subsection{The construction}

\begin{definition}\label{def:construction}
Fix a sequence $(a_j)_{j\ge1}$ that is dense in $\Sph$. (Such a sequence exists because
$\ell_2(\K)$ is separable; for instance, enumerate the normalized nonzero finitely
supported vectors whose coordinates have rational real and imaginary parts.) For
$j \ge 0$, $M > 0$ and $t \in \R$ put
\[
  w_j := 2^{-j}, \qquad M_j := 2^{2^{j+5}}, \qquad
  \phi_M(t) := \frac{t^2}{2} + \frac{1 - \cos(Mt)}{M^2}.
\]
For $x \in \ell_2(\K)$ let $\zeta_j(x) := \ip{x}{a_j}$ and define
\begin{equation}\label{eq:Phi}
  \Phi(x) := \frac12 \norm{x}_2^2 + \sum_{j=1}^\infty w_j\, \phi_{M_j}\bigl(\abs{\zeta_j(x)}\bigr)
\end{equation}
and
\begin{equation}\label{eq:lux}
  \nPhi{x} := \inf\{\lambda > 0 : \Phi(\lambda^{-1} x) \le 1\}.
\end{equation}
For $M > 0$ the \emph{radial profile} $\Gamma_M \colon \K \to \K$ is
\[
  \Gamma_M(\zeta) := \frac{\sin(M\abs{\zeta})}{M\abs{\zeta}}\,\zeta
  \quad (\zeta \ne 0), \qquad \Gamma_M(0) := 0 .
\]
\end{definition}

The series in~\eqref{eq:Phi} converges by Lemma~\ref{lem:Phi-basic} below. We shall
use repeatedly that
\[
  \sum_{j \ge 1} w_j = 1, \qquad M_0 = 2^{32}, \qquad M_1 = 2^{64}, \qquad
  M_{j+1} = M_j^2 \quad (j \ge 0).
\]
The number $M_0$ does not enter the definition of $\Phi$; it appears only in the
final arithmetic of Section~\ref{sec:separation}, as a lower bound for $M_{k-1}$.

\section{Statement of the main results}\label{sec:main}

\begin{theorem}\label{thm:main}
Let $\K \in \{\R, \C\}$, and let $\nPhi{\cdot}$ be defined by~\eqref{eq:lux}. Then:
\begin{enumerate}[label=\textup{(\roman*)}]
\item $\nPhi{\cdot}$ is a norm on $\ell_2(\K)$, and for all $x \in \ell_2(\K)$,
  \[
    \frac{1}{\sqrt2}\,\norm{x}_2 \le \nPhi{x} \le \sqrt{\tfrac32}\,\norm{x}_2 ;
  \]
\item the space $(\ell_2(\K), \nPhi{\cdot})$ contains no monotone basic sequence of
  length three, and in particular no infinite monotone basic sequence.
\end{enumerate}
\end{theorem}

Theorem~\ref{thm:main} is a consequence of the following statement about
Birkhoff--James orthogonality.

\begin{theorem}\label{thm:noBJ}
Let $E \subseteq \ell_2(\K)$ be a $\K$-linear subspace with $\dim_\K E = 2$, and let
$v \in \ell_2(\K)$ be nonzero. Then there exist $e \in E$ and a real number $\mu$ such
that $\nPhi{e + \mu v} < \nPhi{e}$. In particular, $E$ is not Birkhoff--James
orthogonal to $v$ with respect to $\nPhi{\cdot}$.
\end{theorem}

\begin{corollary}\label{cor:FHHMZ}
There exists an infinite-dimensional Banach space, isomorphic to a Hilbert space,
that contains no infinite monotone basic sequence, and indeed no monotone basic
sequence of length three. In particular, the question of \cite[\S4.9]{FHHMZ2011} has a
negative answer.
\end{corollary}

\begin{corollary}\label{cor:projections}
Let $P$ be a bounded linear projection on $(\ell_2(\K), \nPhi{\cdot})$ with
$\norm{P} = 1$. If $\dim P(\ell_2(\K)) \ge 2$, then $P$ is the identity. In other
words, the space has no one-complemented subspace of dimension at least two other
than itself.
\end{corollary}

\begin{remark}\label{rem:length-two}
Length three in Theorem~\ref{thm:main} cannot be replaced by length two. Let $X$ be a
normed space with $\dim X \ge 2$ and let $x_1 \in X$ be nonzero. By the Hahn--Banach
theorem there exists $f \in X^*$ with $\norm{f} = 1$ and $f(x_1) = \norm{x_1}$. Choose
a nonzero $x_2 \in \ker f$. For all scalars $a_1, a_2$,
\[
  \norm{a_1 x_1} = \abs{f(a_1 x_1 + a_2 x_2)} \le \norm{a_1 x_1 + a_2 x_2},
\]
so $(x_1, x_2)$ is a monotone basic sequence of length two.
\end{remark}

The next lemma makes precise the connection between monotone basic sequences of
length three and one-complemented subspaces of dimension two.

\begin{lemma}\label{lem:three-dim}
Let $X$ be a normed space over $\K$. The following are equivalent:
\begin{enumerate}[label=\textup{(\alph*)}]
\item $X$ contains a monotone basic sequence of length three;
\item there are a two-dimensional subspace $E \subseteq X$ and a nonzero $v \in X$
  with $E \BJ v$;
\item some three-dimensional subspace $F \subseteq X$ contains a two-dimensional
  subspace $E$ that is the range of a norm-one projection $P\colon F \to F$.
\end{enumerate}
In particular, if $\dim X \ge 3$ and $X$ has a one-complemented subspace of
dimension two, then $X$ contains a monotone basic sequence of length three.
\end{lemma}

\begin{proof}
(a)$\Rightarrow$(b). Let $(x_1, x_2, x_3)$ be a monotone basic sequence of length
three. If $a_1x_1 + a_2x_2 = 0$, then~\eqref{eq:monotone} with $k = 1$, $m = 2$ gives
$\norm{a_1x_1} \le 0$, so $a_1 = 0$ because $x_1 \ne 0$, and then $a_2 = 0$. Hence
$E := \operatorname{span}_\K\{x_1, x_2\}$ is two-dimensional,
and~\eqref{eq:monotone} with $k = 2$, $m = 3$ says that $E \BJ x_3$.

(b)$\Rightarrow$(c). If $E \BJ v$ with $v \ne 0$, then $v \notin E$ (otherwise take
$e = v$ and $\mu = -1$). Put $F := E \oplus \K v$ and $P(e + \mu v) := e$ for
$e \in E$, $\mu \in \K$. Then $\norm{P(e + \mu v)} = \norm{e} \le \norm{e + \mu v}$, so
$\norm{P} = 1$.

(c)$\Rightarrow$(a). Pick a nonzero $x_3 \in \ker P$, and choose $x_1, x_2 \in E$ as
in Remark~\ref{rem:length-two}, applied to the normed space $E$. For all scalars
$a_1, a_2, a_3$,
\[
  \norm{a_1x_1} \le \norm{a_1x_1 + a_2x_2}
  = \norm{P(a_1x_1 + a_2x_2 + a_3x_3)} \le \norm{a_1x_1 + a_2x_2 + a_3x_3},
\]
which gives~\eqref{eq:monotone} for all $1 \le k \le m \le 3$.

For the last statement, restrict a norm-one projection of $X$ onto a two-dimensional
subspace $E$ to $E \oplus \K v$, where $v$ is any nonzero vector in its kernel, and
apply (c)$\Rightarrow$(a).
\end{proof}

We now derive Theorem~\ref{thm:main} and the corollaries from
Theorem~\ref{thm:noBJ} and Proposition~\ref{prop:lux}. The remainder of the paper
proves these two results.

\begin{proof}[Proof of Theorem~\ref{thm:main}, assuming Theorem~\ref{thm:noBJ}]
Part~(i) is Proposition~\ref{prop:lux}(i). Part~(ii) follows from
Lemma~\ref{lem:three-dim}, since by Theorem~\ref{thm:noBJ} no two-dimensional
subspace of $(\ell_2(\K), \nPhi{\cdot})$ is Birkhoff--James orthogonal to a nonzero
vector.
\end{proof}

\begin{proof}[Proof of Corollary~\ref{cor:FHHMZ}]
An infinite monotone basic sequence would contain a monotone basic sequence of length
three, namely its first three terms. By Theorem~\ref{thm:main}(i) the space $(\ell_2(\K), \nPhi{\cdot})$ is a Banach space
isomorphic to $\ell_2(\K)$, and by Theorem~\ref{thm:main}(ii) it contains no
monotone basic sequence of length three.
\end{proof}

\begin{proof}[Proof of Corollary~\ref{cor:projections}]
Suppose that $\norm{P} = 1$, $\dim P(\ell_2(\K)) \ge 2$ and $P \ne I$. Choose a
two-dimensional subspace $E \subseteq P(\ell_2(\K))$ and $x$ with $Px \ne x$, and put
$v := x - Px$. Then $v \ne 0$ and $Pv = 0$. For $e \in E$ and $\mu \in \K$ we have
$P(e + \mu v) = e$, hence
\[
\nPhi{e} \le \norm{P}\,\nPhi{e + \mu v} = \nPhi{e + \mu v}.
\]
This contradicts Theorem~\ref{thm:noBJ}.
\end{proof}

\subsection*{Structure of the proof of Theorem~\ref{thm:noBJ}}

The proof has four parts.
\begin{enumerate}[label=(\alph*)]
\item \emph{Calculus} (Sections~\ref{sec:gamma}--\ref{sec:Phi}). The functional
  $\Phi$ is convex and $C^{1,1}$, with an explicit $3$-Lipschitz gradient.
\item \emph{Reduction} (Section~\ref{sec:reduction}). If $\nPhi{e} \le \nPhi{e + tv}$
  for all $e \in E$ and $t \in \R$, then $\ipR{\nabla\Phi(e)}{v} = 0$ on
  $E \cap \{\Phi = 1\}$; moreover there are an index $k$ and an orthonormal pair
  $p, q \in E$ adapted to $a_k$ and $v$ with appropriate properties.
\item \emph{Level curve} (Section~\ref{sec:curve}). Over the interval $I = (\frac{-1}{2}, \frac{1}{2})$, the curve $\{\Phi = 1\} \cap \operatorname{span}_\R\{p,q\}$ is a
  graph $t \mapsto tp + \sigma(t)q$ for some $\sigma \in C^1(I)$ with $\abs{\sigma'} \le 11$  and $\sigma'$
  $1250$-Lipschitz, independently of $E$, $v$ and $k$.
\item \emph{Frequency separation} (Section~\ref{sec:separation}). A second
  difference of $t \mapsto \ipR{\nabla\Phi(tp + \sigma(t)q)}{v}$ at scale
  $h = \pi/(\rho M_k)$ isolates the $k$-th oscillation, which yields a contradiction.
\end{enumerate}

\section{The radial profile}\label{sec:gamma}

In this section $M > 0$. The map $\Gamma_M$ is the gradient (with respect to
$\Re(\zeta\overline{\delta})$) of $\zeta \mapsto (1 - \cos(M\abs{\zeta}))/M^2$; this
is the oscillatory part of the gradient of $\Phi$.

\begin{remark}[The real case]\label{rem:real}
If $\K = \R$, then $\Gamma_M(t) = \sin(Mt)/M$ is smooth with derivative $\cos(Mt)$, and
all statements of this section are immediate. The radial profile is needed only to
make $\Phi$ invariant under multiplication by complex numbers of modulus one.
\end{remark} 
We write, for $r > 0$,
\[
  f(r) := \frac{\sin r}{r}, \qquad g(r) := \cos r - f(r),
\]
so that $\Gamma_1(z) = f(\abs{z})\,z$ for $z \ne 0$.

\begin{lemma}\label{lem:gamma-elementary}
For all $\zeta \in \K$ and $t \in \R$:
\begin{enumerate}[label=\textup{(\roman*)}]
\item $\abs{\Gamma_M(\zeta)} \le 1/M$;
\item $\Gamma_M(t) = \sin(Mt)/M$, where $t$ is regarded as an element of $\K$;
\item $\Gamma_M(\zeta) = M^{-1}\,\Gamma_1(M\zeta)$.
\end{enumerate}
\end{lemma}

\begin{proof}
\begin{enumerate}[label=\textup{(\roman*)}]
    \item For $\zeta \neq 0$ we have
    \[
    \abs{\Gamma_M(\zeta)} = \frac{\abs{\sin(M\abs{\zeta})}}{M\abs{\zeta}}\,\abs{\zeta} \leq \frac{1}{M},
    \]
    and for $\zeta = 0$ the bound holds trivially by definition.

    \item If $t \in \R \setminus \{0\}$, then
    \[
    \Gamma_M(t) = \frac{\sin(M\abs{t})}{M\abs{t}}\, t = \frac{\sgn(t) \sin(Mt)}{M \sgn(t)} = \frac{\sin(Mt)}{M},
    \]
    since $\sin$ is odd.

    \item Since $M > 0$,
    \[
    \Gamma_M(\zeta) = \frac{\sin(M\abs{\zeta})}{M\abs{\zeta}}\, \zeta = M^{-1} \Gamma_1(M \zeta). \qedhere
    \]
\end{enumerate}
\end{proof}

\begin{lemma}[Scalar estimates]\label{lem:scalar}
For every $r \ge 0$,
\begin{equation}\label{eq:scalar1}
  \abs{r\cos r - \sin r} \le \frac{r^2}{2}, \qquad \abs{\sin r - r} \le \frac{r^2}{2}.
\end{equation}
Consequently, for all $r, s > 0$,
\begin{gather}
  \abs{f(r)} \le 1, \qquad \abs{f(r) - 1} \le \frac r2, \qquad \abs{g(r)} \le \frac r2,
  \label{eq:scalar2}\\
  f'(r) = \frac{r\cos r - \sin r}{r^2}, \qquad \abs{f'(r)} \le \frac12,
  \label{eq:scalar3}\\
  \abs{f(r) - f(s)} \le \frac12\abs{r - s}, \qquad
  \abs{g(r) - g(s)} \le \frac32 \abs{r - s}. \label{eq:scalar4}
\end{gather}
\end{lemma}

\begin{proof}
For $a, t \geq 0$ define
\[
h(t)  = t\cos(at) - \sin(t)
\]
and observe that $h(0) = 0$ and,
\[
h'(t) =  \cos(at) - ta \sin(at) - \cos(t)
\]
and,
\[
| h'(t)| \leq | \cos (at) -\cos (t) | + ta |\sin (at)| \leq (|a-1| + a)  t
\]
since $\cos$ is $1$-Lipschitz.
Hence,
\[
h(r)= h(0) + \int_{0}^r h'(t) dt \implies | h(r)| \leq \int_{0}^r |h'(t)| dt  \implies |h(r)| \leq (|a-1| +a) \frac{r^2}{2} 
\]
Taking $a = 1$ and $a = 0$ gives~\eqref{eq:scalar1}. The bound $\abs{f(r)} \leq 1$
follows from $\abs{\sin r} \leq r$, and the remaining inequalities
in~\eqref{eq:scalar2} follow from dividing~\eqref{eq:scalar1} by $r$. The bound
in~\eqref{eq:scalar3} follows from the quotient rule and~\eqref{eq:scalar1}. The first
bound in~\eqref{eq:scalar4} follows from~\eqref{eq:scalar3} and the mean value theorem,
and the second from the triangle inequality, since $\cos$ is $1$-Lipschitz and $f$ is
$\frac{1}{2}$-Lipschitz.

\end{proof}

\begin{definition}\label{def:DGamma}
For $z \in \K$ define a real-linear map $D\Gamma_1(z)\colon \K \to \K$ by
$D\Gamma_1(0) := I$ and, for $z \ne 0$ with $r := \abs{z}$ and $u := z/r$,
\[
  D\Gamma_1(z)\delta := f(r)\,\delta + g(r)\,\Re(u\overline{\delta})\,u
  \qquad (\delta \in \K).
\]
For $M > 0$ and $\zeta \in \K$ put $D\Gamma_M(\zeta) := D\Gamma_1(M\zeta)$.
\end{definition}

\begin{lemma}[Derivative of the radial profile]\label{lem:gamma-deriv}
For every $M > 0$ and $\zeta \in \K$ the map $\Gamma_M$ is real Fr\'echet
differentiable at $\zeta$ with derivative $D\Gamma_M(\zeta)$.
\end{lemma}

\begin{proof}
By Lemma~\ref{lem:gamma-elementary}(iii) and the chain rule,
\[
D\Gamma_M(\zeta)\delta = M^{-1} D\Gamma_1(M\zeta)(M\delta) = D\Gamma_1(M\zeta)\delta
\]
so it suffices to treat $M = 1$.
At $z = 0$ and $d \ne 0$,
\[
\abs{\Gamma_1(d) - d} = \abs{f(\abs d) - 1}\,\abs d \le \frac12 \abs d^2 
\]
by Lemma~\ref{lem:scalar}, so 
\[
\Gamma_1(d) - \Gamma_1(0) - d = o(\abs d) \implies D\Gamma_1(0) = I
\] 
At $z \ne 0$,
the modulus is differentiable on $\K \setminus \{0\}$ with
$D\abs{\cdot}(z)\delta = \Re(z\overline{\delta})/\abs z$. By the chain and product
rules, with $r = \abs z$ and $u = z/r$,
\[
  D\Gamma_1(z)\delta = f(r)\delta + f'(r)\,\frac{\Re(z\overline{\delta})}{r}\,z
  = f(r)\delta + r f'(r)\,\Re(u\overline{\delta})\,u ,
\]
and $r f'(r) = \cos r - f(r) = g(r)$ by~\eqref{eq:scalar3}.
\end{proof}

\begin{lemma}[Bounds on the derivative]\label{lem:gamma-bounds}
For all $z, z_1, z_2 \in \K$,
\begin{equation}\label{eq:DGamma-bounds}
  \norm{D\Gamma_1(z)} \le 1, \qquad \norm{D\Gamma_1(z) - I} \le \abs z, \qquad
  \norm{D\Gamma_1(z_1) - D\Gamma_1(z_2)} \le 6\abs{z_1 - z_2}.
\end{equation}
Consequently $\norm{D\Gamma_M(\zeta)} \le 1$ and
$\norm{D\Gamma_M(\zeta_1) - D\Gamma_M(\zeta_2)} \le 6M\abs{\zeta_1 - \zeta_2}$ for all
$M > 0$ and $\zeta, \zeta_1, \zeta_2 \in \K$.
\end{lemma}

\begin{proof}
The bounds at $z = 0$ are immediate. Let $\delta \in \K$, then
\begin{enumerate}
    \item Let $z \ne 0$, $r = \abs z$, $u = z/r$,  put $a := \Re(u\overline{\delta})$, so that $\abs a \le \abs\delta$. Since $\abs u = 1$, expanding the square gives,
    \begin{align*}
        |D\Gamma_1(z) \delta|^2 & = | f(r) \delta +g(r) a u|^2 \\
        &= f(r)^2  |\delta|^2 + g(r)^2 a^2 |u|^2 + 2 f(r) g(r) a \Re(u\overline{\delta}) \\
        &= f(r)^2 |\delta|^2 + g(r)^2 a^2 + 2f(r) g(r) a^2 \\
        &= f(r)^2 (|\delta|^2 -a^2) + (f(r) + g(r))^2 a^2 \\
        &\leq |\delta|^2 - a^2 + a^2  \\
        &\leq |\delta|^2 
    \end{align*}
Since, $f(r) + g(r) = \cos r$ and $f(r)^2 \le 1$ from ~\eqref{eq:scalar2}.

\item  We have
\[(D\Gamma_1(z) - I)\delta = (f(r) - 1)\delta + g(r)\,a\,u
\]
so
\[\abs{(D\Gamma_1(z) - I)\delta} \le (\abs{f(r) - 1} + \abs{g(r)})\abs\delta \le
r\abs\delta\] by~\eqref{eq:scalar2}.

\item By symmetry assume $r_1 := \abs{z_1} \le r_2 := \abs{z_2}$,
and put $\varepsilon := \abs{z_1 - z_2}$. If $\varepsilon = 0$ there is nothing to prove. If $r_2 \leq 2 \epsilon$ by step~2, 
\[
  \norm{D\Gamma_1(z_1) - D\Gamma_1(z_2)} \le \norm{D\Gamma_1(z_1) - I} + \norm{I - D\Gamma_1(z_2)}
  \le r_1 + r_2 \le 2r_2 \le 4\varepsilon .
\]
So, assume $r_2 > 2\epsilon$, the reverse triangle inequality gives,
\[
r_1 \ge r_2 - \varepsilon > r_2 - r_2/2 = r_2/2 > 0 \]
so both points are nonzero. Let
$u_i := z_i/r_i$ and $a_i := \Re(u_i\overline{\delta})$
and observe the identity,
\[
 u_1 - u_2 = r_1^{-1}(z_1 - z_2) + r_1^{-1}(r_2 - r_1)u_2
\]
which gives,
\[
\abs{u_1 - u_2} \le r_1^{-1}\varepsilon + r_1^{-1}\abs{r_2 - r_1} \le 2\varepsilon/r_1
\]
Moreover,
\[
\abs{a_1 - a_2} = \abs{\Re((u_1 - u_2)\overline{\delta})} \le \abs{u_1 - u_2}\abs\delta
\]
Combining both bounds, we obtain,
\[
  \abs{a_1u_1 - a_2u_2} \le \abs{a_1}\abs{u_1 - u_2} + \abs{a_1 - a_2}\abs{u_2}
  \le 2\abs\delta\,\abs{u_1 - u_2} \le \frac{4\varepsilon}{r_1}\abs\delta .
\]

Now decompose the difference as,
\[
  (D\Gamma_1(z_1) - D\Gamma_1(z_2))\delta = \bigl(f(r_1) - f(r_2)\bigr)\delta
  + \bigl(g(r_1) - g(r_2)\bigr)a_1u_1 + g(r_2)\bigl(a_1u_1 - a_2u_2\bigr).
\]
Using ~\eqref{eq:scalar4} and above bound, we get,
\[
|(D\Gamma_1(z_1) - D\Gamma_1(z_2))\delta| \leq   \frac{1}{2} \epsilon |\delta| + \frac{3}{2} \epsilon |\delta| + r_1 \frac{4\epsilon}{r_1} |\delta| = 6\epsilon |\delta|
\]
since $|g(r_2)| \leq \frac{r_2}{2} < r_1$.
\end{enumerate}
The statements for $D\Gamma_M$ follow from $D\Gamma_M(\zeta) = D\Gamma_1(M\zeta)$.
\end{proof}

\begin{lemma}[Taylor and Lipschitz bounds]\label{lem:gamma-taylor}
For every $M > 0$ and all $\zeta, d, \zeta_1, \zeta_2 \in \K$,
\begin{equation}\label{eq:gamma-taylor}
  \abs{\Gamma_M(\zeta + d) - \Gamma_M(\zeta) - D\Gamma_M(\zeta)d} \le 3M\abs d^2,
  \qquad
  \abs{\Gamma_M(\zeta_1) - \Gamma_M(\zeta_2)} \le \abs{\zeta_1 - \zeta_2}.
\end{equation}
\end{lemma}

\begin{proof}
Fix $z, d \in \K$ and let
\[
\varphi(t) := \Gamma_1(z + td) - \Gamma_1(z) - t\,D\Gamma_1(z)d 
\]
for $t \in [0,1]$. By
Lemmas~\ref{lem:gamma-deriv} and~\ref{lem:gamma-bounds},
\[\abs{\varphi'(t)} = \abs{(D\Gamma_1(z + td) - D\Gamma_1(z))d} \le 6t\abs d^2 \] and the
mean value inequality (Lemma~\ref{lem:mean_value_inequality}) with $B(t) = 3t^2\abs d^2$ gives $\abs{\varphi(1)} \le 3\abs d^2$.
The Lipschitz bound for $\Gamma_1$ follows from the mean value inequality on the convex
set $\K$ and $\norm{D\Gamma_1} \le 1$. For general $M$, by
Lemma~\ref{lem:gamma-elementary}(iii),
\[
  \Gamma_M(\zeta + d) - \Gamma_M(\zeta) - D\Gamma_M(\zeta)d
  = M^{-1}\bigl(\Gamma_1(M\zeta + Md) - \Gamma_1(M\zeta) - D\Gamma_1(M\zeta)(Md)\bigr),
\]
whose modulus is at most $M^{-1}\cdot 3M^2\abs d^2 = 3M\abs d^2$, and similarly
$\abs{\Gamma_M(\zeta_1) - \Gamma_M(\zeta_2)} \le M^{-1}\abs{M\zeta_1 - M\zeta_2}$.
\end{proof}

\section{The functional \texorpdfstring{$\Phi$}{Phi} and its Luxemburg norm}\label{sec:Phi}

\begin{lemma}\label{lem:phi}
Let $M > 0$. Then:
\begin{enumerate}[label=\textup{(\roman*)}]
\item $0 \le \phi_M(t) \le t^2$ for all $t \in \R$;
\item $\phi_M$ is differentiable with $\phi_M'(t) = t + M^{-1}\sin(Mt)$;
\item $\phi_M$ is even, convex, and nondecreasing on $[0,\infty)$.
\end{enumerate}
\end{lemma}

\begin{proof}
Part~(i) follows from $0 \le 1 - \cos y \le y^2/2$, and part~(ii) is a direct
computation. In part~(iii), evenness is clear, convexity follows from
$\phi_M''(t) = 1 + \cos(Mt) \ge 0$, and monotonicity on $[0, \infty)$ follows from
$\phi_M'(t) \ge t - t = 0$ for $t \ge 0$, since $\abs{\sin y} \le \abs y$.
\end{proof}

\begin{lemma}\label{lem:Phi-basic}
The series~\eqref{eq:Phi} converges for every $x \in \ell_2(\K)$, and:
\begin{enumerate}[label=\textup{(\roman*)}]
\item $\frac12 \norm{x}_2^2 \le \Phi(x) \le \frac32\norm{x}_2^2$;
\item $\Phi(\eta x) = \Phi(x)$ for every $\eta \in \K$ with $\abs \eta = 1$;
\item $\Phi$ is convex.
\end{enumerate}
\end{lemma}

\begin{proof}
Since $\norm{a_j}_2 = 1$, the Cauchy--Schwarz inequality gives
$\abs{\zeta_j(x)} \le \norm{x}_2$, so by Lemma~\ref{lem:phi}(i)
\[
0 \le w_j \phi_{M_j}(\abs{\zeta_j(x)}) \le w_j\norm{x}_2^2 \]
As $\sum_j w_j = 1$, the series converges and~(i) holds. Part~(ii) follows from
$\abs{\zeta_j(\eta x)} = \abs{\zeta_j(x)}$. For~(iii), each map
$x \mapsto \abs{\zeta_j(x)}$ is convex and nonnegative, and $\phi_{M_j}$ is convex and
nondecreasing on $[0,\infty)$ by Lemma~\ref{lem:phi}(iii); hence each summand is
convex, and so is the convergent series.
\end{proof}

For $M > 0$ define $\psi_M\colon \K \to \R$ by $\psi_M(\zeta) := \phi_M(\abs\zeta)$.
Then
\[
  \Phi(x) = \frac12\norm{x}_2^2 + \sum_{j=1}^\infty w_j\, \psi_{M_j}(\zeta_j(x)).
\]

\begin{lemma}\label{lem:psi}
Let $M > 0$. The function $\psi_M$ is real Fr\'echet differentiable on $\K$ with
\begin{equation}\label{eq:Dpsi}
  D\psi_M(\zeta)\delta = \Re\bigl((\zeta + \Gamma_M(\zeta))\,\overline{\delta}\bigr),
\end{equation}
the map $\zeta \mapsto \zeta + \Gamma_M(\zeta)$ is $2$-Lipschitz, and for all
$\zeta, d \in \K$,
\begin{equation}\label{eq:psi-taylor}
  \abs{\psi_M(\zeta + d) - \psi_M(\zeta) - D\psi_M(\zeta)d} \le \abs d^2 .
\end{equation}
\end{lemma}

\begin{proof}
At $\zeta = 0$,  by Lemma~\ref{lem:phi}(i), $0 \le \psi_M(d) \le \abs d^2$, so
$D\psi_M(0) = 0$, in agreement with~\eqref{eq:Dpsi} since $\Gamma_M(0) = 0$. At
$\zeta \ne 0$, with $r = \abs\zeta$, the chain rule and Lemma~\ref{lem:phi}(ii) give
\[
  D\psi_M(\zeta)\delta = \phi_M'(r)\,\frac{\Re(\zeta\overline{\delta})}{r}
  = \Bigl(1 + \frac{\sin(Mr)}{Mr}\Bigr)\Re(\zeta\overline{\delta})
  = \Re\bigl((\zeta + \Gamma_M(\zeta))\,\overline{\delta}\bigr),
\]
because $\Gamma_M(\zeta)$ is the real multiple $\sin(Mr)/(Mr)$ of $\zeta$. The map
$\zeta \mapsto \zeta + \Gamma_M(\zeta)$ is $2$-Lipschitz by
Lemma~\ref{lem:gamma-taylor}, so the derivative of
\[
t \mapsto \psi_M(\zeta + td) - \psi_M(\zeta) - t\,D\psi_M(\zeta)d \] on $[0,1]$ is bounded
by $2t\abs d^2$, and the mean value inequality with $B(t) = t^2 |d|^2$ gives~\eqref{eq:psi-taylor}.
\end{proof}

\begin{proposition}[The gradient of $\Phi$]\label{prop:gradient}
For $x \in \ell_2(\K)$ the series
\begin{equation}\label{eq:gradient}
  \nabla\Phi(x) := x + \sum_{j=1}^\infty w_j\bigl(\zeta_j(x) + \Gamma_{M_j}(\zeta_j(x))\bigr)a_j
\end{equation}
converges absolutely in $\ell_2(\K)$, and for all $x, y, d \in \ell_2(\K)$:
\begin{enumerate}[label=\textup{(\roman*)}]
\item $\abs{\Phi(x + d) - \Phi(x) - \ipR{\nabla\Phi(x)}{d}} \le \frac32\norm{d}_2^2$; in
  particular $\Phi$ is real Fr\'echet differentiable with gradient $\nabla\Phi$, and
  $\Phi$ is continuous;
\item $\norm{\nabla\Phi(x) - \nabla\Phi(y)}_2 \le 3\norm{x - y}_2$, $\nabla\Phi(0) = 0$,
  and $\norm{\nabla\Phi(x)}_2 \le 3\norm{x}_2$;
\item $\ipR{\nabla\Phi(x)}{x} \ge \norm{x}_2^2$.
\end{enumerate}
\end{proposition}

\begin{proof}
By Lemma~\ref{lem:gamma-elementary}(i) and $M_j \ge 1$, the $j$-th term
of~\eqref{eq:gradient} has norm at most $w_j(\norm{x}_2 + 1)$, which proves absolute
convergence by completeness of $\ell_2(\K)$. 

Write $F_j(\zeta) := \zeta + \Gamma_{M_j}(\zeta)$ and
$\delta_j := \zeta_j(d)$. Since $\ip{\cdot}{\cdot}$ is linear in the first variable and conjugate-linear in the second, and $w_j$ is real,
\[
  \ipR{w_jF_j(\zeta_j(x))a_j}{d}
  = w_j\Re\bigl(F_j(\zeta_j(x))\,\overline{\delta_j}\bigr)
  = w_j\, D\psi_{M_j}(\zeta_j(x))\delta_j
\]
by~\eqref{eq:Dpsi}, and therefore
\[
\ipR{\nabla\Phi(x)}{d} = \ipR{x}{d} + \sum_j w_j D\psi_{M_j}(\zeta_j(x))\delta_j 
\]
Since the quadratic part satisfies $\frac12\norm{x + d}_2^2 - \frac12\norm{x}_2^2 - \ipR{x}{d} = \frac12\norm{d}_2^2$
and $\zeta_j(x + d) = \zeta_j(x) + \delta_j$, we get
\[
  \Phi(x + d) - \Phi(x) - \ipR{\nabla\Phi(x)}{d}
  = \frac12\norm{d}_2^2 + \sum_{j=1}^\infty w_j R_j ,
\]
where
\[
R_j := \psi_{M_j}(\zeta_j(x) + \delta_j) - \psi_{M_j}(\zeta_j(x))
 - D\psi_{M_j}(\zeta_j(x))\delta_j \]
By~\eqref{eq:psi-taylor} and Cauchy--Schwarz,
$\abs{R_j} \le \abs{\delta_j}^2 \le \norm{d}_2^2$, and $\sum_j w_j = 1$ yields~(i).
A remainder of order $\norm{d}_2^2$ is $o(\norm{d}_2)$, so $\Phi$ is differentiable
with gradient $\nabla\Phi(x)$, hence continuous.

For~(ii), each $F_j$ is $2$-Lipschitz by Lemma~\ref{lem:psi} and
$\abs{\zeta_j(x) - \zeta_j(y)} \le \norm{x - y}_2$, so
\[
\norm{\nabla\Phi(x) - \nabla\Phi(y)}_2 \le (1 + 2\sum_j w_j)\norm{x - y}_2
 = 3\norm{x - y}_2 
 \]
The identity $\nabla\Phi(0) = 0$ follows from
$\Gamma_M(0) = 0$, and the last bound follows by taking $y = 0$.

For~(iii), as above,
$\ipR{\nabla\Phi(x)}{x} = \norm{x}_2^2 + \sum_j w_j
\Re\bigl(F_j(\zeta_j)\,\overline{\zeta_j}\bigr)$ with $\zeta_j = \zeta_j(x)$, and for
$\zeta \ne 0$,
$\Re\bigl((\zeta + \Gamma_M(\zeta))\,\overline{\zeta}\bigr) =
(1 + \sin(M\abs\zeta)/(M\abs\zeta))\abs\zeta^2 \ge 0$.
\end{proof}

\begin{remark}[Uniformity of bounds]
None of the constants $\frac32$, $3$, $3$ depends on the frequencies $M_j$ or on the
directions $a_j$.
\end{remark}

\begin{proposition}[The Luxemburg norm]\label{prop:lux}
The functional $\nPhi{\cdot}$ has the following properties.
\begin{enumerate}[label=\textup{(\roman*)}]
\item It is a norm on $\ell_2(\K)$, and
  $\frac{1}{\sqrt{2}}\norm{x}_2 \le \nPhi{x} \le \sqrt{\frac{3}{2}}\norm{x}_2$ for all $x$.
\item For $x \ne 0$, $\Phi(x/\nPhi{x}) = 1$. Moreover $\nPhi{x} = 1$ if and only if
  $\Phi(x) = 1$, and $\nPhi{x} \ge 1$ implies $\Phi(x) \ge 1$.
\end{enumerate}
\end{proposition}

\begin{proof}
Fix $x \ne 0$ and put $f_x(s) := \Phi(sx)$ for $s \ge 0$.
By Lemma~\ref{lem:Phi-basic} and Proposition~\ref{prop:gradient}(i), $f_x$ is continuous
and convex, $f_x(0) = 0$, and \[
f_x(s) \ge \frac12 s^2\norm{x}_2^2 > 0 \]
for $s > 0$ and $f_x(s) \to \infty$. Observe that if $ 0 \leq s < s'$, let,
\[
t = \frac{s}{s'} s' + (1-\frac{s}{s'}) 0
\]
then,
\[
f_x(s) = f_x(t) \leq \frac{s}{s'} f_x(s')  + (1-\frac{s}{s'}) f_x(0) = \frac{s}{s'} f_x(s') < f_x(s')
\]
So $f_x$ is strictly increasing. The intermediate value
theorem yields a unique $s_x > 0$ with $f_x(s_x) = 1$, and
\[
\{\lambda > 0 : \Phi(\lambda^{-1}x) \le 1\} = [s_x^{-1}, \infty) 
\]
Therefore
$\nPhi{x} = s_x^{-1}$ and $\Phi(x/\nPhi{x})= f_x(s_x) = 1$ and  $\nPhi{0} = 0$.
\begin{enumerate}
    \item If
$\lambda \ge (3/2)^{1/2}\norm{x}_2$, then
$\Phi(\lambda^{-1}x) \le \frac32\lambda^{-2}\norm{x}_2^2 \le 1$ by
Lemma~\ref{lem:Phi-basic}(i). If $\Phi(\lambda^{-1}x) \le 1$, then
$\frac12\lambda^{-2}\norm{x}_2^2 \le 1$, that is, $\lambda \ge 2^{-1/2}\norm{x}_2$ which implies the equivalence with $|| \cdot ||_2$. Also, positive definiteness is easily obtained from this equivalence since $|| \cdot||_2$ is positive definite.

\item Let $\mu \in \K \setminus \{0\}$ and write
$\mu = \abs \mu\,\eta$ with $\abs\eta = 1$. By Lemma~\ref{lem:Phi-basic}(ii),
$\Phi(\lambda^{-1}\mu x) = \Phi(\lambda^{-1}\abs \mu\, x)$, so the admissible set for
$\mu x$ is $\abs \mu$ times the admissible set for $x$ which gives
$\nPhi{\mu x} = \abs \mu\,\nPhi{x}$.

\item Let $x, y \ne 0$, $\alpha := \nPhi{x}$ and
$\beta := \nPhi{y}$. By the first step and convexity,
\[
  \Phi\Bigl(\frac{x + y}{\alpha + \beta}\Bigr)
  = \Phi\Bigl(\frac{\alpha}{\alpha+\beta}\cdot\frac{x}{\alpha}
         + \frac{\beta}{\alpha+\beta}\cdot\frac{y}{\beta}\Bigr) \le 1,
\]
so $\nPhi{x + y} \le \alpha + \beta$.

\end{enumerate}
For level set equivalence, observe for $x \ne 0$ we have $\nPhi{x} = 1$ if and only if
$s_x = 1$, which by strict monotonicity holds if and only if $f_x(1) = \Phi(x) = 1$. If
$\nPhi{x} \ge 1$, then $s_x \le 1$ and $\Phi(x) = f_x(1) \ge f_x(s_x) = 1$.
\end{proof}
\section{Reduction to a vanishing derivative}\label{sec:reduction}

\begin{lemma}[Fermat step]\label{lem:fermat}
Let $e, v \in \ell_2(\K)$ with $\Phi(e) = 1$, and suppose that
$\nPhi{e} \le \nPhi{e + tv}$ for all $t \in \R$. Then $\ipR{\nabla\Phi(e)}{v} = 0$.
\end{lemma}

\begin{proof}
By Proposition~\ref{prop:lux}(ii), $\nPhi{e} = 1$, hence $\nPhi{e + tv} \ge 1$ and
therefore $\Phi(e + tv) \ge 1 = \Phi(e)$ for every $t \in \R$. Thus the function
$t \mapsto \Phi(e + tv)$ attains its minimum at $t = 0$. By
Proposition~\ref{prop:gradient}(i) and the chain rule, it is differentiable at $0$
with derivative $\ipR{\nabla\Phi(e)}{v}$, which therefore vanishes.
\end{proof}

\begin{lemma}[Normalization]\label{lem:normalize}
Let $E \subseteq \ell_2(\K)$ be a subspace with $\dim_\K E = 2$, let $v \ne 0$, and
put $v_0 := v/\norm{v}_2$. There exist an index $k \ge 1$ and vectors
$p, q \in E \cap \Sph$ with $\ip{p}{q} = 0$ such that
\[
  c := \Re\ip{v_0}{a_k} > \tfrac12, \qquad
  \rho := \ip{p}{a_k} \in (\tfrac12, 1], \qquad \ip{q}{a_k} = 0 .
\]
\end{lemma}

\begin{proof}
The linear functional $e \mapsto \ip{e}{v_0}$ on the two-dimensional space $E$ has a
nontrivial kernel, so there is $u \in E \cap \Sph$ with $\ip{u}{v_0} = 0$. Consider the
bisector
\[
z := \frac{u + v_0}{\sqrt{2}},
\]
which lies in $\Sph$ because $u$ and $v_0$ are orthonormal, and satisfies
$\ip{u}{z} = \ip{z}{v_0} = 2^{-1/2}$. Since $(a_j)$ is dense in $\Sph$, there is $k$
with $\norm{a_k - z}_2 < \frac{1}{10}$. By the Cauchy--Schwarz inequality,
\[
  \Re\ip{v_0}{a_k} \ge \Re\ip{v_0}{z} - \norm{a_k - z}_2 > 2^{-1/2} - 0.1 > \tfrac12,
  \qquad
  \abs{\ip{u}{a_k}} \ge \abs{\ip{u}{z}} - \norm{a_k - z}_2 > \tfrac12 .
\]
Let $P_E$ denote the orthogonal projection onto $E$. Since $P_E$ is self-adjoint and
$P_E u = u$, we have
\[
\norm{P_E a_k}_2 \ge \abs{\ip{u}{P_E a_k}} = \abs{\ip{P_E u}{a_k}} = \abs{\ip{u}{a_k}} > \frac12 .
\]
Put $p := P_E a_k/\norm{P_E a_k}_2 \in E \cap \Sph$, and let $q \in E \cap \Sph$
be orthogonal to $p$. Then
\[
  \ip{p}{a_k} = \ip{p}{P_E a_k} = \norm{P_E a_k}_2 \in (\tfrac12, 1],
  \qquad
  \ip{q}{a_k} = \ip{q}{P_E a_k} = \norm{P_E a_k}_2\,\ip{q}{p} = 0. \qedhere
\]
\end{proof}

\begin{remark}[Geometric picture of the normalization]
We pick a direction $a_k$ halfway between $E$ and $v$. Its component in $E$ makes the
$k$-th coordinate $\zeta_k$ vary along $E$, and its component along $v$ makes this
variation visible in the derivative in the direction $v$. We then choose coordinates
in $E$ so that $\zeta_k$ sees only $p$ and vanishes on $q$.
\end{remark}

\section{The level curve as a graph}\label{sec:curve}

Throughout this section, $p, q \in \Sph$ satisfy $\Re\ip{p}{q} = 0$, so that
\begin{equation}\label{eq:pythagoras}
  \norm{sp + s'q}_2^2 = s^2 + s'^2 \qquad (s, s' \in \R),
\end{equation}
that is, $p$ and $q$ are orthonormal for $\ipR{\cdot}{\cdot}$. Let
$I := (-\frac12, \frac12)$.

\begin{lemma}[The level curve as a graph]\label{lem:graph}
Let $p$, $q$ and $I$ be as above.
\begin{enumerate}[label=\textup{(\roman*)}]
\item For each $t \in I$ there is a unique $\sigma(t) > 0$ with
  $\Phi(tp + \sigma(t)q) = 1$. The point $\gamma(t) := tp + \sigma(t)q$ satisfies
  $\norm{\gamma(t)}_2 \le \sqrt 2$.
\item Put $\alpha(t) := \ipR{\nabla\Phi(\gamma(t))}{p}$ and
  $\beta(t) := \ipR{\nabla\Phi(\gamma(t))}{q}$. Then $\beta(t) > \frac25$ for $t \in I$,
  the function $\sigma$ is continuously differentiable on $I$, and
  $\sigma' = -\alpha/\beta$.
\item $\abs{\sigma'(t)} < 11$ for $t \in I$; consequently $\gamma$ is $11$-Lipschitz
  on $I$.
\item $\abs{\sigma'(s) - \sigma'(t)} \le 1250\abs{s - t}$ for $s, t \in I$; consequently
  $\abs{\sd\sigma(t)} \le 1250\,h^2$ whenever $h \ge 0$ and $t \pm h \in I$.
\end{enumerate}
These constants do not depend on $p$ and $q$.
\end{lemma}

\begin{proof}
\Step{(i) Existence and uniqueness.} Fix $t \in I$ and put 
\[
F_t(s) := \Phi(tp + sq)
\]
for $s \in \R$. By Lemma~\ref{lem:Phi-basic} and Proposition~\ref{prop:gradient},
$F_t$ is convex and continuous and,
\[
F_t(0) = \Phi(tp) \le \frac32 t^2 < \frac38 , \qquad F_t(s) \ge \frac12(t^2 + s^2) \to \infty
\]
By the intermediate value
theorem the equation $F_t(s) = 1$ has a solution $s \in (0, \infty)$. If $0 < s_1 < s_2$
were two solutions, convexity would give
\[
F_t(s_1) \le (1 - s_1/s_2)F_t(0) + (s_1/s_2)F_t(s_2) < 1 \], a contradiction. Finally
$\frac12\norm{\gamma(t)}_2^2 \le \Phi(\gamma(t)) = 1$ by Lemma~\ref{lem:Phi-basic}(i).

\Step{(ii) Regularity.} By Proposition~\ref{prop:gradient}(i) and the chain rule,
$F_t$ is differentiable with \[
F_t'(s) = \ipR{\nabla\Phi(tp + sq)}{q} \]
In particular
$F_t'(\sigma(t)) = \beta(t)$ as defined above. Convexity of $F_t$ implies that,
\[
F_t(y) \geq F_t(x) + F'_t(x)(y-x)
\]
Choose $y =0$ and $x= \sigma(t)$ then we have,
\[
F_t(0) \ge F_t(\sigma(t)) - \sigma(t)F_t'(\sigma(t)) 
\]
 using
$\sigma(t) \le \norm{\gamma(t)}_2 \le \sqrt2$,
\[
  \beta(t) \ge \frac{1 - F_t(0)}{\sigma(t)} > \frac{1 - 3/8}{\sqrt2} = \frac{5}{8\sqrt2} > \frac25 .
\]
The function $G(t, s) = \Phi(tp + sq)$ on $\R^2$ has the partial derivatives,
\[
\partial_tG(t,s) = \ipR{\nabla\Phi(tp + sq)}{p}, \qquad  \partial_sG(t,s) = \ipR{\nabla\Phi(tp + sq)}{q}
\]
which are continuous
because $\nabla\Phi$ is Lipschitz; hence it is of class $C^1$. Fix $t_0 \in I$. Since
the partial derivative in $s$ at $(t_0, \sigma(t_0))$ equals $\beta(t_0) > 0$, the
implicit function theorem \cite[\S10.2]{Dieudonne1969} provides open intervals
$J \ni t_0$ and $J' \ni \sigma(t_0)$, with $J \subseteq I$ and $J' \subseteq (0,\infty)$ (shrinking $J$ if necessary, since $\sigma(t_0) > 0$),
and a $C^1$ function $s\colon J \to J'$ such that $\Phi(tp + s(t)q) = 1$ for $t \in J$.
By the uniqueness in~(i), $s = \sigma$ on $J$. Hence $\sigma$ is $C^1$ near $t_0$, and
differentiating $\Phi(tp + \sigma(t)q) = 1$ gives $\alpha + \sigma'\beta = 0$.

\Step{(iii) Bound on $\sigma'$.} By~\eqref{eq:pythagoras} the vectors $p, q$ are
orthonormal for $\ipR{\cdot}{\cdot}$, so Bessel's inequality and
Proposition~\ref{prop:gradient}(ii) give
\begin{equation}\label{eq:alphabeta}
  \alpha(t)^2 + \beta(t)^2 \le \norm{\nabla\Phi(\gamma(t))}_2^2 \le 9\norm{\gamma(t)}_2^2 \le 18 .
\end{equation}
Hence $\abs{\alpha} \le 3\sqrt2$, and since $\beta > \frac25$,
\[
\abs{\sigma'} = \abs\alpha/\beta < 3\sqrt2\cdot\frac52 = \frac{15}{\sqrt2} \approx 10.61 < 11.
\]
Since $\gamma'(t) = p + \sigma'(t)q$, we get
$\norm{\gamma'(t)}_2 = (1 + \sigma'(t)^2)^{1/2} < (1 + 112.5)^{1/2} < 11$, and $\gamma$ is $11$-Lipschitz
on $I$ by the mean value inequality.

\Step{(iv) Lipschitz bound for $\sigma'$.} Let $s, t \in I$. By~(iii) and
Proposition~\ref{prop:gradient}(ii),
\[
\norm{\nabla\Phi(\gamma(s)) - \nabla\Phi(\gamma(t))}_2 \le 33\abs{s - t} \]
So $\alpha$
and $\beta$ are $33$-Lipschitz on $I$. By~\eqref{eq:alphabeta},
$\abs{\alpha} + \abs{\beta} \le \sqrt2\,(\alpha^2 + \beta^2)^{1/2} \le 6$. The identity
\[
  \sigma'(s) - \sigma'(t) = \frac{(\alpha(t) - \alpha(s))\beta(s) + \alpha(s)(\beta(s) - \beta(t))}{\beta(s)\beta(t)}
\]
and $\beta > \frac25$ gives,
\[
\abs{\sigma'(s) - \sigma'(t)} \le 33\cdot 6\cdot\frac{25}{4}\abs{s - t}
= 1237.5\abs{s - t} \le 1250\abs{s - t}. \]
Finally, if $t \pm h \in I$, then
\[
  \sd\sigma(t) = \int_0^h \bigl(\sigma'(t + \tau) - \sigma'(t - \tau)\bigr)\,d\tau ,
  \qquad
  \abs{\sd\sigma(t)} \le \int_0^h 1250\cdot 2\tau\,d\tau = 1250\,h^2. \qedhere
\]
\end{proof}

\section{Frequency separation and the proof of Theorem~\ref{thm:noBJ}}\label{sec:separation}

\begin{lemma}[Splitting of the directional derivative]\label{lem:split}
Let $v \in \Sph$, put
\[
  \tilde v := v + \sum_{i=1}^\infty w_i\,\ip{v}{a_i}\,a_i,
\]
and for $x \in \ell_2(\K)$ and $j \ge 1$ put
$O_j(x) := w_j\,\Re\bigl(\Gamma_{M_j}(\zeta_j(x))\,\ip{a_j}{v}\bigr)$. Then
$\norm{\tilde v}_2 \le 2$, $\abs{O_j(x)} \le w_j/M_j$, and
\begin{equation}\label{eq:split}
  \ipR{\nabla\Phi(x)}{v} = \ipR{x}{\tilde v} + \sum_{j=1}^\infty O_j(x).
\end{equation}
\end{lemma}

\begin{proof}
The bound on $\tilde v$ follows from $\abs{\ip{v}{a_i}} \le 1$ and $\sum_i w_i = 1$,
and the bound on $O_j$ from Lemma~\ref{lem:gamma-elementary}(i). By~\eqref{eq:gradient},
linearity of $\ip{\cdot}{v}$ in the first variable, and continuity,
\[
  \ipR{\nabla\Phi(x)}{v} = \ipR{x}{v} + \sum_{j=1}^\infty w_j
  \Re\bigl(\zeta_j(x)\,\ip{a_j}{v}\bigr) + \sum_{j=1}^\infty w_j
  \Re\bigl(\Gamma_{M_j}(\zeta_j(x))\,\ip{a_j}{v}\bigr).
\]
The second sum is $\sum_j O_j(x)$. Since $\zeta_j(x) = \ip{x}{a_j}$ and
$\ip{a_j}{v} = \overline{\ip{v}{a_j}}$, each term of the first sum equals
$w_j \Re\ip{x}{\ip{v}{a_j}a_j} = \ipR{x}{w_j\ip{v}{a_j}a_j}$. This
gives~\eqref{eq:split}.
\end{proof}

\begin{lemma}[Second differences of compositions]\label{lem:sd-comp}
Let $W, Y$ be real normed spaces, and let $F\colon W \to Y$ be differentiable with
\[
\norm{DF(z)} \le A, \qquad \norm{F(z + d) - F(z) - DF(z)d} \le \frac B2\norm d^2
\]
for all $z, d \in W$. Let $\eta$ be a map from an interval $J \subseteq \R$ to $W$, and let
$t \in \R$ and $h \ge 0$ satisfy $t \pm h \in J$,
\[
\norm{\eta(t \pm h) - \eta(t)} \le Lh, \qquad \norm{\sd\eta(t)} \le Ch^2
\]
Then, we have the second difference of composition is bounded by,
\[\norm{\sd(F\circ\eta)(t)} \le (AC + BL^2)h^2\]
\end{lemma}

\begin{proof}
Write $z := \eta(t)$ and $d_\pm := \eta(t \pm h) - z$, so that
$d_+ + d_- = \sd\eta(t)$. Then
\[
  \sd(F\circ\eta)(t) = \sum_{\pm}\bigl(F(z + d_\pm) - F(z) - DF(z)d_\pm\bigr)
  + DF(z)(d_+ + d_-),
\]
and the three terms are bounded by $\frac B2L^2h^2$, $\frac B2L^2h^2$ and $ACh^2$.
\end{proof}

\begin{proof}[Proof of Theorem~\ref{thm:noBJ}]
Suppose, to reach a contradiction, that $\dim_\K E = 2$, $v \ne 0$, and
$\nPhi{e} \le \nPhi{e + \mu v}$ for all $e \in E$ and all $\mu \in \R$.

\Step{Step 1: Setting up.} Let $v_0$, $k$, $p$, $q$, $c$ and $\rho$ be as in
Lemma~\ref{lem:normalize}, and let $\sigma$ and $\gamma(t) = tp + \sigma(t)q$, $t \in I$,
be as in Lemma~\ref{lem:graph} which applies because 
\[
\ip{p}{q} = 0 \implies \ipR{p}{q} = 0
\]
Each $\gamma(t)$ is a real linear combination of $p, q \in E$, so $\gamma(t) \in E$ and
$\Phi(\gamma(t)) = 1$, so $\nPhi{\gamma(t)} = 1$ by Proposition~\ref{prop:lux}(ii). Since $sv_0 = (s/\norm{v}_2)v$ is a real multiple of $v$ for
every $s \in \R$, the hypothesis gives $\nPhi{\gamma(t)} \le \nPhi{\gamma(t) + sv_0}$ for
all $s \in \R$, and
Lemma~\ref{lem:fermat} yields
\[
  Z(t) := \ipR{\nabla\Phi(\gamma(t))}{v_0} = 0 \qquad \text{for all } t \in I.
\]
By Lemma~\ref{lem:split} applied to $v_0$, the directional derivative splits into a slowly varying part and oscillatory parts:
\[
Z = Q + \sum_j O_j 
\]
on $I$ where
$Q(t) := \ipR{\gamma(t)}{\tilde v}$ and $O_j(t) := O_j(\gamma(t))$.

\Step{Step 2: The resonant term.} By the choice of $p$ and $q$, the $k$-th coordinate along the curve (the resonant direction) is
\[
  \zeta_k(\gamma(t)) = t\,\ip{p}{a_k} + \sigma(t)\,\ip{q}{a_k} = \rho t \in \R .
\]
By Lemma~\ref{lem:gamma-elementary}(ii), $\Gamma_{M_k}(\rho t) = M_k^{-1}\sin(M_k\rho t)$
is real, and therefore
\[
  O_k(t) = \frac{w_k\,c}{M_k}\,\sin(M_k\rho t), \qquad c = \Re\ip{a_k}{v_0} = \Re\ip{v_0}{a_k} .
\]
Now we conveniently choose a scale where second difference of resonant term is not too small. To do this, put 
\[
h := \pi/(\rho M_k), \qquad  t_1 := h/2 \]
Since $\rho > \frac12$ and
$M_k \ge M_1 = 2^{64}$, we have $h < 2\pi/M_k$ and $t_1 \pm h \in I$. The phases at
$t_1 + h$, $t_1 - h$ and $t_1$ are $\frac{3\pi}{2}$, $-\frac{\pi}{2}$ and $\frac{\pi}{2}$,
so
\begin{equation}\label{eq:resonant}
  \sd O_k(t_1) = \frac{w_k c}{M_k}\bigl(-1 - 1 - 2\bigr) = -\frac{4w_kc}{M_k},
  \qquad
  \abs{\sd O_k(t_1)} > \frac{2w_k}{M_k} .
\end{equation}

\Step{Step 3: Orders of the remaining terms.} Since $Z \equiv 0$ on $I$, we have
$\sd Z(t_1) = 0$; as the series $\sum_j O_j$ converges absolutely at every point, the
second difference may be taken termwise and triangle inequality yields,
\begin{equation}\label{eq:triangle}
  \abs{\sd O_k(t_1)} \le \abs{\sd Q(t_1)}
  + \sum_{j < k}\abs{\sd O_j(t_1)} + \Bigl|\sd\Bigl(\sum_{j > k} O_j\Bigr)(t_1)\Bigr| .
\end{equation}
We bound the three terms.
\begin{itemize}
\item For the quadratic term, observe \[
Q(t) = t\,\ipR{p}{\tilde v} + \sigma(t)\,\ipR{q}{\tilde v} \]
we have
  \[\sd Q = \ipR{q}{\tilde v}\,\sd\sigma
  \]
  So $\abs{\sd Q(t_1)} \le 2\cdot 1250\,h^2$ by
  Lemmas~\ref{lem:split} and~\ref{lem:graph}(iv).

\item For the low-frequency term $j < k$ observe that,
\[
O_j = w_j\,F\circ\eta 
\]
with
  \[
  F(\zeta) := \Re(\Gamma_{M_j}(\zeta)\ip{a_j}{v_0}), \qquad
  \eta(t) := \zeta_j(\gamma(t)) = t\ip{p}{a_j} + \sigma(t)\ip{q}{a_j}\]
  By Lemmas~\ref{lem:gamma-bounds} and~\ref{lem:gamma-taylor} we may take $A = 1$ and
  $B = 6M_j$ in Lemma~\ref{lem:sd-comp}. From Lemma~\ref{lem:graph}, we observe $\gamma$ is $11$-Lipschitz on $I$ and
  $\sd\eta = \ip{q}{a_j}\,\sd\sigma$ and we  may take $L = 11$ and $C = 1250$. Hence
  \[
  \abs{\sd O_j(t_1)} \le w_j(1250 + 726\,M_j)h^2 
  \]
  Since $\sum_{j < k} w_j < 1$ and
  $M_j \le M_{k-1}$ for $j < k$,
  \[
    \sum_{j < k}\abs{\sd O_j(t_1)} \le (1250 + 726\,M_{k-1})h^2 ;
  \]
  for $k = 1$ the sum is empty and the bound holds trivially.
\item For high frequency term $j > k$,  we have, 
\[
\abs{O_j} \le w_j/M_j \le w_j/M_{k+1} = w_j/M_k^2 
\] 
so, we get
\[
\abs{\sum_{j > k} O_j} \le 2^{-k}M_k^{-2} \]
everywhere and the corresponding
  second difference is at most $4\cdot 2^{-k}M_k^{-2}$.
\end{itemize}

\Step{Step 4: These orders are incompatible.} Inserting these bounds and~\eqref{eq:resonant}
into~\eqref{eq:triangle}, using 
\[
h^2 < 4\pi^2/M_k^2 < 40/M_k^2 
\]
and multiplying by
$2^kM_k$ and with  double exponential growth $M_k = M_{k-1}^2$, we have
\[
  2 < \frac{40\cdot 2^k\,(3750 + 726\,M_{k-1}) + 4}{M_{k-1}^2}.
\]
Since $M_{k-1} \ge M_0 = 2^{32} > 3750$ and $2^kM_{k-1} \ge 4$, the numerator is at most
\[
(40\cdot 727 + 1)\,2^kM_{k-1} = 29081\cdot 2^kM_{k-1}
\]
Moreover
$2^k/M_{k-1} = 2^{\,k - 2^{k+4}} \le 2^{-31}$, because $2^{k+4} - k$ is increasing in
$k$ and equals $31$ for $k = 1$. Hence
\[
  2 < 29081\cdot 2^{-31} < 2^{15}\cdot 2^{-31} = 2^{-16},
\]
a contradiction.
\end{proof}
This completes the proofs of Theorems~\ref{thm:noBJ} and~\ref{thm:main}.

\section{Concluding remarks}\label{sec:remarks}

\begin{remark}[$C^2$ smoothness of the norm]\label{rem:smooth}
The functional $\Phi$ is in fact of class $C^2$, with
$\norm{d}_2^2 \le D^2\Phi(x)[d,d] \le 3\norm{d}_2^2$. Indeed, write the gradient
series~\eqref{eq:gradient} as $x + \sum_j T_j(x)$ with
$T_j(x) := w_jF_j(\zeta_j(x))a_j$ and $F_j = \mathrm{id} + \Gamma_{M_j}$. By
Lemmas~\ref{lem:gamma-deriv} and~\ref{lem:gamma-bounds}, $F_j$ is $C^1$ with
$\norm{DF_j} \le 2$, so $T_j$ is $C^1$ with $\norm{DT_j(x)} \le 2w_j$. The series of
derivatives therefore converges uniformly on $\ell_2(\K)$, so $\nabla\Phi$ is $C^1$
with $D\nabla\Phi(x) = I + \sum_j DT_j(x)$ \cite[\S8.6]{Dieudonne1969}, and
\[
  D^2\Phi(x)[d,d] = \norm{d}_2^2 + \sum_{j} w_j\Bigl(\abs{\delta_j}^2
  + \Re\bigl(D\Gamma_{M_j}(\zeta_j(x))\delta_j\;\overline{\delta_j}\bigr)\Bigr),
  \qquad \delta_j = \zeta_j(d),
\]
where each bracket lies in $[0, 2\abs{\delta_j}^2]$ because
$\norm{D\Gamma_{M_j}} \le 1$. By Proposition~\ref{prop:gradient}(iii), the derivative
of $\lambda \mapsto \Phi(x/\lambda)$ is at most $-\lambda^{-3}\norm{x}_2^2 < 0$ for
$x \ne 0$, so the implicit function theorem shows that $\nPhi{\cdot}$ is of class
$C^2$ on $\ell_2(\K)\setminus\{0\}$. Thus even a $C^2$ norm equivalent to the Hilbert
norm need not admit monotone basic sequences.
\end{remark}

\begin{remark}[The role of the parameters]
Only the following properties of the parameters are used: $\sum_j w_j = 1$, the bound
$\abs{\Gamma_M} \le 1/M$, the doubly exponential growth $M_{j+1} = M_j^2$, which
makes the contributions of lower and higher frequencies negligible compared with the
resonant one, and the size of $M_0$, which absorbs the numerical constants. The
constants in Lemma~\ref{lem:graph} do not depend on the subspace $E$ or on $v$, and
this uniformity is what allows a single index $k$ to be chosen after $E$ and $v$ are
fixed.
\end{remark}

\begin{remark}[Almost isometric renorming]\label{rem:almost}
The distortion of the renorming can be made arbitrarily small. Fix
$\varepsilon \in (0, 1]$ and an integer $N \ge 5$ with $2^{2^N} \ge 3750/\varepsilon$, put
$M_j' := 2^{2^{j+N}}$ for $j \ge 0$, and let
\[
  \Phi_\varepsilon(x) := \frac12\norm{x}_2^2
    + \varepsilon\sum_{j=1}^\infty w_j\,\phi_{M_j'}\bigl(\abs{\zeta_j(x)}\bigr),
  \qquad N_\varepsilon(x) := \sqrt2\,\norm{x}_{\Phi_\varepsilon}.
\]
Then $\frac12\norm{x}_2^2 \le \Phi_\varepsilon(x) \le (\frac12 + \varepsilon)\norm{x}_2^2$,
so $\norm{x}_2 \le N_\varepsilon(x) \le (1 + 2\varepsilon)^{1/2}\norm{x}_2 \le
(1 + \varepsilon)\norm{x}_2$, and $(\ell_2(\K), N_\varepsilon)$ contains no monotone basic
sequence of length three. Indeed, Sections~\ref{sec:gamma}--\ref{sec:curve} apply to
$\Phi_\varepsilon$ with the same constants, since multiplying the oscillatory part by
$\varepsilon \le 1$ only improves them and $M_1' \ge 2^{64}$. In
Section~\ref{sec:separation}, $\tilde v$ becomes $v + \varepsilon\sum_iw_i\ip{v}{a_i}a_i$
and every $O_j$ acquires a factor $\varepsilon$, while the bound $2500h^2$ for the slowly
varying part is unchanged. Step~4 then reads
\[
  2 < \frac{40\cdot 2^k\bigl(2500/\varepsilon + 1250 + 726M_{k-1}'\bigr) + 4}{M_{k-1}'^2}
  \le 29081\cdot\frac{2^k}{M_{k-1}'} \le 29081\cdot 2^{1 - 2^N} < 2^{-16},
\]
where we used $2500/\varepsilon + 1250 \le M_0' \le M_{k-1}'$ and
$2^k/M_{k-1}' = 2^{\,k - 2^{k-1+N}} \le 2^{1 - 2^N}$; this is again a contradiction.
\end{remark}

The construction uses the Hilbert space structure heavily and suggests several questions.

\begin{question}
Does every infinite-dimensional Banach space admit an equivalent norm with no
monotone basic sequence? What about $c_0$ and $\ell_p$ for $p \ne 2$?
\end{question}

\begin{question}[{\cite[Question~7.3]{Randrianantoanina2001}}]
Does every infinite-dimensional Banach space admit an equivalent norm without
nontrivial one-complemented subspaces of dimension at least two? This would be an
infinite-dimensional analogue of the theorem of Bosznay and Garay \cite{BG1986};
Corollary~\ref{cor:projections} gives such a norm on Hilbert space.
\end{question}

\section*{Acknowledgments}
This work was carried out with the assistance of Claude, an AI model developed by Anthropic. The author formulated the problem and proposed the central idea of the construction: a convex perturbation of the Hilbert norm along a dense sequence of directions. Claude proposed the doubly exponential growth of the frequencies, $M_{j+1} = M_j^2$, which is used in the frequency-separation argument of Section~\ref{sec:separation}. The author independently verified all proofs and calculations and takes full responsibility for the content of this paper.

The author thanks W.~B.~Johnson and F.~Baudier for helpful comments.


\end{document}